\pdfoutput=1
\documentclass[journal]{new-aiaa}
\usepackage[utf8]{inputenc}

\usepackage{graphicx}
\usepackage{amsmath}
\usepackage[version=4]{mhchem}
\usepackage{siunitx}
\usepackage{longtable,tabularx}
\usepackage{needspace,float}

\usepackage{gensymb}
\usepackage{xcolor}

\usepackage{subcaption}

\usepackage{tikz}

\definecolor{greencheck}{RGB}{0,100,0}

\newcommand{\wall}{s}

\usepackage{cleveref}
\crefname{equation}{Eq.}{Eqs.}
\Crefname{equation}{Equation}{Equations}
\crefname{figure}{Fig.}{Figs.}
\Crefname{figure}{Figure}{Figures}

\title{High-order adaptive coupling strategies\\for flow--material interaction}

\author{Laurent François\footnote{Research Scientist, DMPE, ONERA, laurent.francois@onera.fr}}
\affil{DMPE, ONERA, Université Paris-Saclay, 91120, Palaiseau, France}

\author{Bruno Dias\footnote{Formerly Research Scientist,
Thermal Protection Materials Branch. Currently Senior Research
Engineer, von Karman Institute for Fluid Dynamics,
Rhode-Saint-Gen\`ese, Belgium. Member AIAA.
Email: bruno.dias@vki.ac.be.}}

\affil{Oak Ridge Associated Universities at NASA Ames Research Center,
Moffett Field, CA 94035, USA}

\begin{document}

\maketitle

\begin{abstract}
Predicting the response of ablating materials during atmospheric entry requires accurate coupling between the hypersonic flow and the material response. The temporal approximation of surface temperature and heat flux exchanged between the different computational domains affects accuracy, stability, and computational work. We use an entry trajectory for the Uranus Orbiter and Probe (UOP) mission concept as a case study to assess the high-order adaptive multistep coupling strategy. The comparison examines the effects of coupling order and explicit or implicit treatment, using solver-evaluation counts as a measure of computational work. Typical first-order coupling is limited in accuracy, while second-order explicit coupling is competitive at looser error targets. Higher-order explicit coupling schemes undergo severe time-step reductions near peak heating, but their implicit counterparts prove very effective for moderate to tight error tolerances.
\end{abstract}

\section{Introduction}

Coupled flow--material simulations are required for the design of the thermal protection system (TPS) of a vehicle entering an atmosphere at high speeds.
During atmospheric entry, aerodynamic heating changes the surface temperature and drives ablation, which in turn modifies the boundary conditions for the flow.
Such simulations must represent and resolve accurately the interaction between the surrounding flow and the evolving material response, while limiting the work required to advance the flow and material solvers over a complete trajectory. The temporal accuracy and stability of the coupling strategy therefore play a central role in the reliability and cost of the coupled calculation.

Monolithic solvers~\cite{Dias2023,Dias2024,Schrooyen2016a,Weng2017,Duzel2020,Henneaux2019,Henneaux2020} integrate aerothermal and material models within a single computational framework. Resolving the fast flow dynamics throughout an entry trajectory can increase their computational cost. Partitioned approaches instead allow each model to use its own numerical treatment and exchange information (coupling variables) through a coupling interface~\cite{liu2005coupling}. This flexibility makes the temporal treatment of the interface quantities an important part of the numerical method.

Common partitioned implementations hold the exchanged quantities constant over each coupling interval~\cite{Zibitsker2022a,Zibitsker2022,Schroeder_2024}, leading to first-order coupling accuracy.
The coupling time step is usually fixed and must be carefully chosen so as to balance accuracy and computational work as the conditions evolve \cite{crouse2025step}. The typical explicit coupling can face stability restrictions, which can be overcome by an implicit coupling, at the cost of performing multiple iterations per coupling step~\cite{Dias2020b,Schrooyen2018,Chen2014}. Comparing these approaches therefore requires a joint assessment of temporal accuracy, stability, and computational work.

The multistep coupling strategy~\cite{coupled2023,simon_multistep_2025} introduces a polynomial approximation of the coupling variables in time, enabling high-order time accuracy. The method provides an error-based coupling step size adaptation and naturally extends to iterative implicit coupling, while remaining very close to traditional first-order partitioned coupling.
In this contribution, we assess both explicit and implicit variants of this framework at different orders and tolerances. The objective is to determine how these choices affect the accuracy of the coupled solution, the evolution of the coupling time step, and the number of solver evaluations.

A Uranus entry problem provides a common test case for this assessment. Its changing heating conditions allow us to examine coupling behavior across an entry trajectory, including near peak heating. The simplified physical model limits the number of coupling variables and the computational cost of each solver, keeping the comparison focused on the numerical coupling strategy.

Section~\ref{section:codes} defines the flow and material equations, their boundary conditions, and the exchanged quantities. Section~\ref{section:coupling} describes the temporal coupling. Section~\ref{section:results} specifies the Uranus entry test case, including the species and reaction models, and compares the coupling schemes.

\section{Flow, material, and interface models}
\label{section:codes}

We couple a stagnation-line flow model to a one-dimensional material-response model in spherical geometry. Section~\ref{sec:solvers} introduces the two solvers, including the tabulated flow response, and \cref{sec:coupling_interface} defines their boundary conditions and exchanged quantities. Section~\ref{section:trajectory} specifies the species, reaction models, and material assumptions for the Uranus entry test case.

\Needspace{10\baselineskip}
\subsection{Flow and material solvers}
\label{sec:solvers}

We compute the flow with \textsc{Stagline}~\cite{Munafo2014}, a finite-volume solver for multicomponent reacting flows along the stagnation line of an axisymmetric body~\cite{Klomfass1997,Kitamura2013}. The solver utilizes Mutation++\footnote{\url{https://github.com/mutationpp/Mutationpp}}~\cite{Scoggins2020} for the physico-chemical models, including thermodynamic and transport properties~\cite{Magin2004,Magin2004a,Magin2004b}, chemical production and gas--surface rates.
More details on the physico-chemical models and related applications to meteor entry, coupled flow--radiation calculations, ablation, and high-enthalpy ground testing are available in Refs.~\cite{dias_luminosity_2020,soucasse_flow-radiation_2016,scoggins_adaptive_2015,scoggins_coupled_2015,helber_experimental_2016,turchi_duplication_2021}.

For each prescribed trajectory time $t$ and surface temperature $T_{\wall}$, \textsc{Stagline} computes a steady-flow solution using time-marching techniques, utilizing freestream conditions at each point from the prescribed trajectory.
To compare coupling orders and tolerances, we tabulate the convective heat flux $q_{\mathrm{conv}}$, mass blowing rate $\dot{m}$, and surface gas-mixture enthalpy $h_{\wall,\mathrm{gas}}$ from precomputed \textsc{Stagline} solutions as functions of $(t,T_{\wall})$. Radial basis function interpolation supplies values between sampled states and replaces repeated steady flow solves.
Section~\ref{section:trajectory} specifies the trajectory and the treatment of early entry.

Regarding the material counter-side, we developed a one-dimensional material-response solver for heat conduction in the solid yielding,
\begin{equation}
    \rho_{\mathrm s}c_{p,\mathrm s}\,\partial_t T
    -\nabla\cdot\left(k_{\mathrm s}\nabla T\right)=0,
    \label{eq:HeatEq}
\end{equation}
where $\rho_{\mathrm s}$, $c_{p,\mathrm s}$, and $k_{\mathrm s}$ denote the solid density, specific heat, and thermal conductivity, and we compute the boundary conditions using a surface energy balance in \cref{eq:surface_energy_balance}.
The surface radius $r_{\wall}$ decreases as the material loses mass:
\begin{equation}
    \frac{\mathrm d r_{\wall}}{\mathrm d t}
    =-\frac{\dot m}{\rho_{\mathrm s}},
    \label{eq:regression}
\end{equation}
where $\dot m$ is the outward mass flux in $\mathrm{kg\,m^{-2}\,s^{-1}}$, obtained from the surface mass balance in \cref{eq:right_hand_side}.

We discretize the material equation with a second-order finite-volume method and integrate it with the fifth-order adaptive implicit scheme \textsc{Radau5}~\cite{hairer_book2}. As the surface recedes, we compress the material mesh uniformly and account for mesh motion with an arbitrary Lagrangian--Eulerian formulation.
Non-uniform meshes are used in the solid and flow domains, with cell clustering near the surface to accurately capture the heat transfer.

\Needspace{7\baselineskip}
\subsection{Boundary conditions and coupling interface}
\label{sec:coupling_interface}

The surface mass balance (SMB) estimates the species boundary conditions and mass blowing rate for the flow solver, while the surface energy balance (SEB) determines the heat flux entering the solid and supplies the thermal boundary condition for the material-response solve -- both balances describe conservation at the same gas--solid interface.

For a prescribed surface temperature $T_{\wall}$, we solve the SMB for each  species equation, yielding,
\begin{equation}
    \boldsymbol J_{i,\wall}\cdot\boldsymbol n+y_{i,\wall}\dot m
    =\omega_i^{\mathrm{cat}}+\omega_i^{\mathrm{sub}},
    \qquad i\in\mathcal S,
    \label{eq:right_hand_side}
\end{equation}
where, on the left-hand side, $\boldsymbol J_{i,\wall}$ is the diffusive mass flux and the second term is the advective mass flux. The terms $\omega_i^{\mathrm{cat}}$ and $\omega_i^{\mathrm{sub}}$ are the catalytic and sublimation production terms for species $i$, in $\mathrm{kg\,m^{-2}\,s^{-1}}$.

For a surface without pyrolysis-gas injection, summing the balances and using $\sum_i\boldsymbol J_{i,\wall}=0$ and $\sum_i\omega_i^{\mathrm{cat}}=0$ gives
\begin{equation}
    \dot m
    =\sum_{i\in\mathcal S}
    \left(\omega_i^{\mathrm{cat}}+\omega_i^{\mathrm{sub}}\right)
    =\sum_{i\in\mathcal S}\omega_i^{\mathrm{sub}},
    \label{eq:sublimation_total_mass_flux}
\end{equation}
where \cref{section:trajectory} details the production terms used in this work.

Regarding the SEB, we define $q_{\mathrm{conv}}$ as the convective heat flux from the gas toward the surface and $q_{\mathrm{cond}}$ as the conductive heat flux into the solid, such that,
\begin{equation}
    q_{\mathrm{cond}}
    =q_{\mathrm{conv}}
    -\dot m(h_{\wall,\mathrm{gas}}-h_{\wall,\mathrm{solid}})
    -\epsilon\sigma T_{\wall}^4.
    \label{eq:surface_energy_balance}
\end{equation}
The convective heat flux includes the conductive and diffusive heat fluxes in the gas.
The CFD solver estimates the $q_{\mathrm{conv}}$ and the gas-mixture enthalpy $h_{\wall,\mathrm{gas}}$,
the material model supplies the solid enthalpy $h_{\wall,\mathrm{solid}}$
and $\dot m$ is computed via the SMB.
The quantities $\epsilon$ and $\sigma$ denote the surface emissivity and Stefan--Boltzmann constant.
For the thermal coupling, the material solver provides the surface temperature $T_{\wall}$, which we impose as a Dirichlet boundary condition for the flow. The flow solver supplies the convective heat flux $q_{\mathrm{conv}}$, the gas-mixture enthalpy at the surface $h_{\wall,\mathrm{gas}}$, and the surface mass flux $\dot m$. On the material side, we use these quantities to evaluate the SEB and impose the resulting conductive heat flux $q_{\mathrm{cond}}$ as a Neumann boundary condition for the material-response model such that,
\begin{equation}
    q_{\mathrm{cond}}
    =k_{\mathrm s}
    \left.\frac{\partial T}{\partial n}\right|_{r_{\wall}^-}.
    \label{eq:material_surface_flux}
\end{equation}.

\section{High-order adaptive multistep coupling strategies}
\label{section:coupling}

Coupling schemes define how the exchanged quantities are treated over each time interval and are a key element of a coupled simulation framework.
We first describe conventional partitioned schemes, then the multistep approximation, in particular its implicit variant and its time-step adaptation capability.

\subsection{Partitioned time integration}

Consider two codes, each solving one subsystem. Spatial discretization gives the subsystem state $y_i$ and the evolution equation $\mathrm d_t y_i=f_i(t,y_i,u_i)$, where $u_i$ contains inputs supplied by the other subsystem. Each code integrates its equations over a coupling interval:
\begin{equation}
    \label{eq:code}
    y_i^{n+1} = y_i^n + \int_{t_n}^{t_{n+1}} f_i(t, y_i(t), u_i(t)) dt
\end{equation}
Each code uses its own time integration scheme (e.g., adaptive implicit Runge-Kutta, CFL-based explicit integration...) and may use smaller internal time steps to satisfy its own integration tolerance. The coupling inputs can represent boundary conditions or volume sources, through which the subsystems are coupled.
We write $u_1=h_1(y_2)$ and $u_2=h_2(y_1)$ when each code computes the required output independently.
A joint interface calculation may instead give, for example, $u_1=h_1(y_1,y_2)$.

For the thermal interface in \cref{sec:coupling_interface}, $u_1=T_{\wall}$ and $u_2=q_{\mathrm{cond}}$. The material solver advances its temperature field in physical time; the flow evaluation returns the quasi-steady response for the prescribed $t$ and $T_{\wall}$.

The classical partitioned coupled approach consists of running both codes either sequentially (Gauss-Seidel or Lie-splitting-like scheme, also known as the conventional sequential staggered scheme in the fluid-structure community~\cite{farhat2000}) or simultaneously (Jacobi or conventional parallel staggered scheme), synchronizing them by exchanging the required coupling data at prescribed time steps. Denote by $\Delta t$ the coupling time step, i.e., the distance between two consecutive coupling time points. It can be shown that these schemes are 1\textsuperscript{st}-order accurate in time because of the piecewise-constant temporal representation of the coupling variables.
Furthermore, the explicit, non-iterative nature of these couplings may reduce the overall numerical stability, requiring lower coupling time steps.

A 2\textsuperscript{nd}-order extension of the Gauss-Seidel approach also exists, known as the improved sequential staggered scheme~\cite{farhat2000}, in which both codes are offset by $\Delta t/2$. This scheme can be reinterpreted as a Strang splitting applied to a system combining all unknowns from both codes, with two split operators, one for each physics. Thus, it is known~\cite{strang1968} that no higher-order scheme of this type can be constructed unless negative or complex time steps are used, which are prohibited in most codes.

\subsection{Multistep coupling}

Let us denote $U$, $Y$, $F$ and $H$ the concatenations of the $u_i$, $y_i$ vectors, $f_i$ and $h_i$ operators, respectively.
In particular, we can write $U=H(Y)$.
The multistep coupling procedure~\cite{coupled2023} introduces $\hat{U}$, a polynomial approximation in time of the coupling data $U$, obtained for instance by extrapolation from multiple past coupling points:
\begin{equation}
    \hat{U} = \Psi(U^n, \ldots, U^{n-k};~ t_n, \ldots, t_{n-k})
\end{equation}
where the interpolation operator $\Psi$ usually corresponds to a Lagrange formula, and $k$ is the polynomial degree.

The codes then integrate \cref{eq:code} with $u_i(t)$ replaced by $\hat{u_i}(t)$, the corresponding subvector of $U$. Thus, the overall temporal integration over a single coupling step reads:
\begin{equation}
    Y^{n+1} = Y^n + \int_{t_n}^{t_{n+1}} F(t, Y(t), \hat{U}(t)) dt
\end{equation}
\noindent which can be summarized with a global operator $G$ as $Y_{n+1} = G(Y_{n}, \hat{U}; \Delta t)$, with $\Delta t=t_{n+1}-t_n$ the coupling time step. After each coupling step, the coupling data $U$ is updated and new polynomial approximations are formed for the next step.

The replacement of the piecewise-constant inputs of the traditional partitioned approach by these polynomials is the ingredient that enables higher orders to be reached.
It has been shown that the multistep coupling approach yields a global temporal error $O(\Delta t^{k+1})$, provided that the codes integrate \cref{eq:code} with a negligible error compared to the coupling error, i.e., use error-controlled adaptive time-stepping or schemes of at least the same order as the coupling~\cite{francois2022,coupled2023,simon_multistep_2025}.
Note that for $k=0$ we recover the previous 1\textsuperscript{st}-order Jacobi scheme. Hence, the multistep scheme can be seen as a higher-order generalization of this procedure.
A Gauss-Seidel approach can also be obtained by updating the relevant components of $U$ after each solver call.

\subsection{Implicit coupling}

When $\hat{U}$ is defined by extrapolation from the past, the coupling procedure is explicit and may be prone to instability when the coupling is stiff/strong.
To improve coupling stability, an implicit variant can be obtained by introducing the yet-unknown future coupling data $U^{n+1}$ in the approximation as follows:
\begin{equation}
    \hat{U} = \Psi(U^{n+1}, \ldots, U^{n-k+1};~ t_{n+1}, \ldots, t_{n-k+1})
\end{equation}

We determine these unknowns by requiring the updated and predicted coupling variables to agree at $t_{n+1}$:
\begin{equation}
    \label{eq:fixedpoint}
     U^{n+1} = H(Y^{n+1}) = H(G(\Psi(U^{n+1}); \Delta t))
\end{equation}
\noindent where the dependencies of $G$ and $\Psi$ on the past have been omitted for simplicity.
Therefore, the coupling data $U^{n+1}$ is a fixed-point solution for the operator $H \circ G \circ \Psi$. Various methods, e.g., fixed-point, relaxation, or Newton-like procedures, can solve it, and
the initial explicit extrapolation is a natural initial guess.
It has been shown that the implicit approach may greatly improve the stability of the coupling \cite{coupled2023,simon_multistep_2025}.

\subsection{Error estimation and time-step adaptation}
\label{section:coupling:error_estimate}
The coupling time step can be dynamically adapted by relying on estimates of the coupling error. A useful estimate can be built as the difference between the extrapolated coupling variables $\hat{U}(t_{n+1})$ and the updated values $H(Y_{n+1})$, which quantifies how accurate the initial prediction was.
It can be shown that this error estimate $e(\Delta t)$ behaves as $O(\Delta t^{k+1})$. The relative coupling error is measured as:
\begin{equation}
    \epsilon(\Delta t) = \left|\dfrac{e(\Delta t)}{\mathrm{atol} + \mathrm{rtol}|U_{n}|}\right|_\infty
\end{equation}
We divide component-wise and measure the scaled error with the infinity norm, using absolute and relative tolerances $\mathrm{atol}$ and $\mathrm{rtol}$. For an estimate proportional to $\Delta t^{k+1}$, the step-size controller proposes
\begin{equation}
    \Delta t_{\mathrm{new}}=\alpha\,\Delta t\,[\epsilon(\Delta t)]^{-1/(k+1)}.
    \label{eq:proposed_step_controller}
\end{equation}
Here $\alpha$ is a safety factor set to 0.85. If $\epsilon(\Delta t)>1$, we reject the step and retry with a reduced step size until the estimated error satisfies the acceptance criterion.
The relative time step variation from one step or one try to the next is bounded in $[0.1, 2]$. The user suggests the initial coupling step size, and it is dynamically reduced if the error is too large. Note that, due to the multistep nature of the scheme, the first coupling step is first-order accurate in time (second-order achievable if implicit) because no past data is available. The order then increases gradually as past data is acquired, up to the specified order. Thus, the initial steps must be sufficiently small so as not to dominate the overall global error of the coupling.

For implicit coupling, using the previous error estimate by comparing the initial extrapolation and the final converged values may be impractical because the error estimate has the same stability as the explicit coupling. One solution is to compute two implicitly coupled solutions at different coupling orders and compare them; however, this would roughly double the simulation cost. Therefore, in this work we propose another estimate.
After the implicit solution is computed from coupling times $t_n$ to $t_{n+1}=t_n +\Delta t$, a simple explicit coupling step from $t_n$ to $t_{n}+\Delta t/2$ is performed using the same polynomial approximation. Comparing the polynomial approximation with the updated coupling variables at this intermediate time provides, at the cost of an additional subsystem integration, an alternative error estimate:
\begin{equation}
    \label{eq:esitmate:midpoint}
    \epsilon_{mid}(\Delta t) = \left| \dfrac{ H(G(\Psi(U^{n+1}); \frac{\Delta t}{2})) - U_{mid}}{ \mathrm{atol} + \mathrm{rtol}|U_{mid}|} \right|_\infty
\end{equation}
with $U_{mid}=\Psi(U^{n+1})(t_n + \frac{\Delta t}{2})$, the prediction evaluated at the midpoint. This estimate requires the codes to go back to their $t_n$ state (as for an implicit iteration or a refused step) and integrate only halfway through. This estimate has the same dependence on $\Delta t$; hence, the time step controller is unchanged. In our test, this estimate is useful, since accurate and stable schemes, e.g., implicit with the previous embedded estimate, may take too large steps and miss out some important parts of the upstream conditions' temporal evolution (e.g., the relatively sudden peak heating), since these conditions are not predicted by the coupling scheme and are only known to the fluid solver in our setup.

The controller adjusts the coupling time step to keep the estimated error within the prescribed tolerance.
A potential instability leads to a large estimate error, triggering a time restriction that ensures the coupling step size remains within the coupling's stability domain. Explicit coupling, especially at order 3 and above, is prone to this issue; therefore, some problems may require an implicit coupling or a lower order.

\subsection{Implementation and tolerances}

The multistep coupling strategy is implemented in the Python package \textsc{Rhapsopy}\footnote{\url{https://github.com/hpc-maths/Rhapsopy}} as a demonstrator.
Each code is interfaced to \textsc{Rhapsopy} via a wrapper object that handles the transfer of the predicted variables to the codes and drives their temporal evolution.
An HPC version is being implemented at ONERA in the coupling library \textsc{Catapult}\footnote{\url{https://github.com/onera/catapult}}, which can be used in conjunction with any spatial coupling library
(e.g. CWIPI \cite{nasa_summer_report_2026}).

When an adaptive coupled integration is performed, the user must provide the tolerances $\mathrm{rtol}$ and $\mathrm{atol}$ for the error estimate. In turn, \textsc{Rhapsopy} asks the codes to solve their internal dynamics with an integration error of $\mathrm{rtol}/20$. Quasi-steady solvers would need to converge their solution to a similar level of accuracy.
With implicit coupling, the fixed-point process converges to within a relative accuracy of $\mathrm{rtol}/5$.
These tolerance ratios aim to keep subsystem solution and fixed-point errors smaller than the coupling error.
They are chosen based on previous experience. Tightening the subsystem tolerance further will increase the computational cost of each iteration, but will not affect the number of coupling iterations if the corresponding error is already negligible compared to $\mathrm{rtol}$. Tightening the fixed-point convergence tolerance will increase the number of coupling iterations without improving the quality of the error estimate, and thus the overall solution.
In this contribution, we always use $\mathrm{atol}=\mathrm{rtol}$, and the $\mathrm{rtol}$ term dominates since the coupling variables are on the order of $10^3$-$10^6$.

\section{Assessment of coupling strategies}
\label{section:results}
We first specify the trajectory, gas mixture, surface reactions, and material assumptions for the Uranus entry test case. We then present the flow and material response and compare coupling time steps and work--precision results.
\subsection{Uranus entry test case}
\label{section:trajectory}

\begin{figure}[H]
    \centering
    \includegraphics[width=0.5\linewidth]{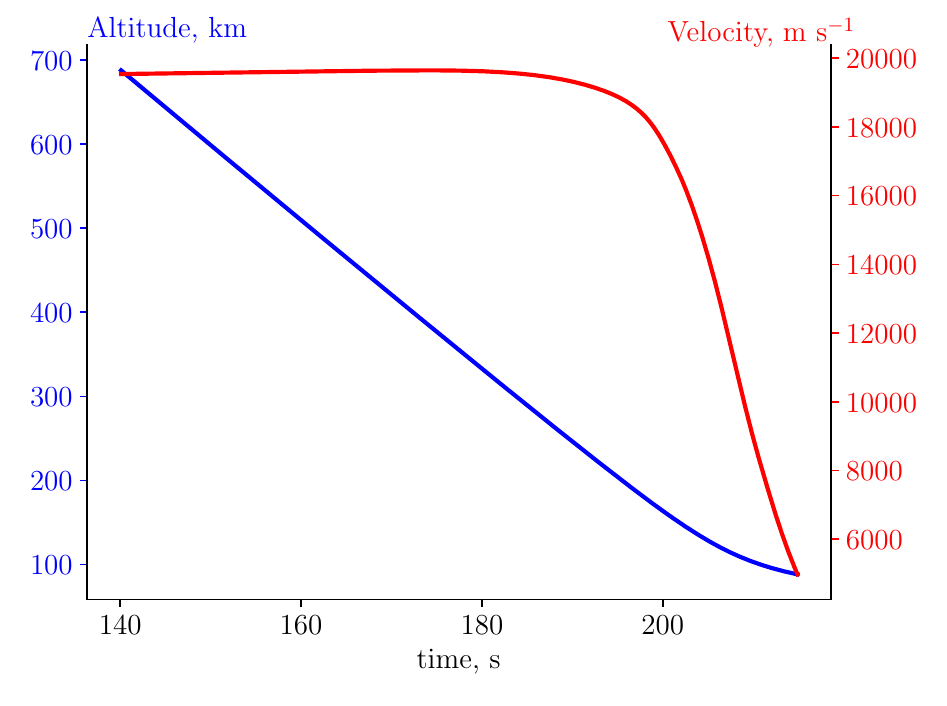}
    \caption{Trajectory of the Uranus entry test case}
    \label{fig:results:trajectory}
\end{figure}

We use a probe-entry trajectory associated with the Uranus Orbiter and Probe mission concept~\cite{Origins2022,Origins2021}.
The trajectory follows the hyperbolic probe entry of \citet{Carroll2023} as shown in \cref{fig:results:trajectory}.
Moreover, we assume the objects initially have a spherical size corresponding to a radius of $1~\mathrm m$.

We increase the sampling density of the flow tables near peak heating, between $t=190$ and $200~\si{\second}$~\cite{Carroll2023}. For $t<140~\si{\second}$, where rarefaction limits the continuum flow model, we approximate the convective heat flux by linear interpolation from zero at $t=0$ to the \textsc{Stagline} value at $t=140~\si{\second}$ for the prescribed $T_{\wall}$. This approximation extends the coupled calculation to the start of the trajectory.

The atmospheric species are \ce{He}, \ce{H2}, and \ce{H}, while carbon sublimation additionally produces gaseous \ce{C3} at the surface, as specified below. \
We describe hydrogen dissociation and gas-phase recombination with the reaction model of Ref.~\cite{Leibowitz_1976}:
\begin{equation}
    \ce{H2 + M <=> 2H + M},\qquad \ce{M = H, He}. \tag{R1}
    \label{eq:hydrogen_dissociation}
\end{equation}
Here \ce{M} denotes the third body. We evaluate the collision integrals for transport properties with the Pirani potential~\cite{Pirani_2004,Bellas_Chatzigeorgis_2022}. The flow model neglects any ionization and gas radiation effects.

We assume that the heat shield is a nonporous carbon solid with surface emissivity $\epsilon=0.85$. We neglect phenolic resin decomposition and pyrolysis-gas transport.
As for the catalytic recombination, we consider the following reaction:
\begin{equation}
    \ce{2H -> H2}. \tag{R2},
    \label{eq:H2_recombi}
\end{equation}
which produces the following catalytic production term in \cref{eq:right_hand_side}:
\begin{equation}
    \omega_{\mathrm H}^{\mathrm{cat}}=-\gamma_{\mathrm H}\Gamma_{\mathrm H},
    \qquad \omega_{\mathrm H_2}^{\mathrm{cat}}=\gamma_{\mathrm H}\Gamma_{\mathrm H},
    \qquad \omega_i^{\mathrm{cat}}=0\quad(i\ne\mathrm H,\mathrm H_2),
    \label{eq:SMB}
\end{equation}
with $\gamma_{\mathrm H}$ the catalytic coefficient, set to 1 in this work, i.e., a fully catalytic surface.
The incident mass flux of atomic hydrogen is
\begin{equation}
    \Gamma_{\mathrm H}
      =\rho_{\mathrm H,\wall}\sqrt{\frac{RT_\wall}{2\pi M_{\mathrm H}}},
    \label{eq:hydrogen_incident_flux}
\end{equation}
where $\rho_{\mathrm H,\wall}$ and $M_{\mathrm H}$ are the partial density at the surface and molar mass of atomic hydrogen.

The carbon sublimation reaction,
\begin{equation}
    \ce{3C(s) <=> C3} \tag{R3}
    \label{eq:carbon_sublimation}
\end{equation}
is obtained from \citet{Park2001} and includes the reverse condensation reaction, where the sublimation production term for \ce{C3} is,
\begin{equation}
    \omega^{\mathrm{sub}}_{\mathrm{C}_3}
    = \beta_{\mathrm{C}_3}(T_{\wall})
      \left[\rho_{\mathrm{C}_3,\mathrm{eq}}(T_{\wall})-\rho_{\mathrm{C}_3,\wall}\right]
      \sqrt{\frac{R T_{\wall}}{2\pi M_{\mathrm{C}_3}}},
    \label{eq:carbon_sublimation_rate}
\end{equation}
where $\rho_{\mathrm{C}_3,\wall}$ is the partial density at the surface, and $M_{\mathrm{C}_3}=3M_{\mathrm C}$.
The sublimation coefficient yields
\begin{equation}
    \beta_{\mathrm{C}_3}(T_{\wall})
      =30\exp\!\left(-\frac{21\,490\,\mathrm K}{T_{\wall}}\right),
    \label{eq:park_sublimation_probability}
\end{equation}
and the equilibrium vapor density,
\begin{equation}
     \rho_{\mathrm{C}_3,\mathrm{eq}}(T_{\wall})
      =\frac{M_{\mathrm{C}_3} A_{\mathrm{C}_3}}{T_{\wall}}
        \exp\!\left(-\frac{59\,410\,\mathrm K}{T_{\wall}}\right),
      \qquad A_{\mathrm{C}_3}=1.90\times10^9\,\mathrm{mol\,K\,m^{-3}}.
    \label{eq:park_sublimation_equilibrium}
\end{equation}

\subsection{Flow and material response}

\begin{figure}[htbp]
    \centering
    \begin{subfigure}[b]{0.45\textwidth}
        \centering
        \includegraphics[width=\textwidth]{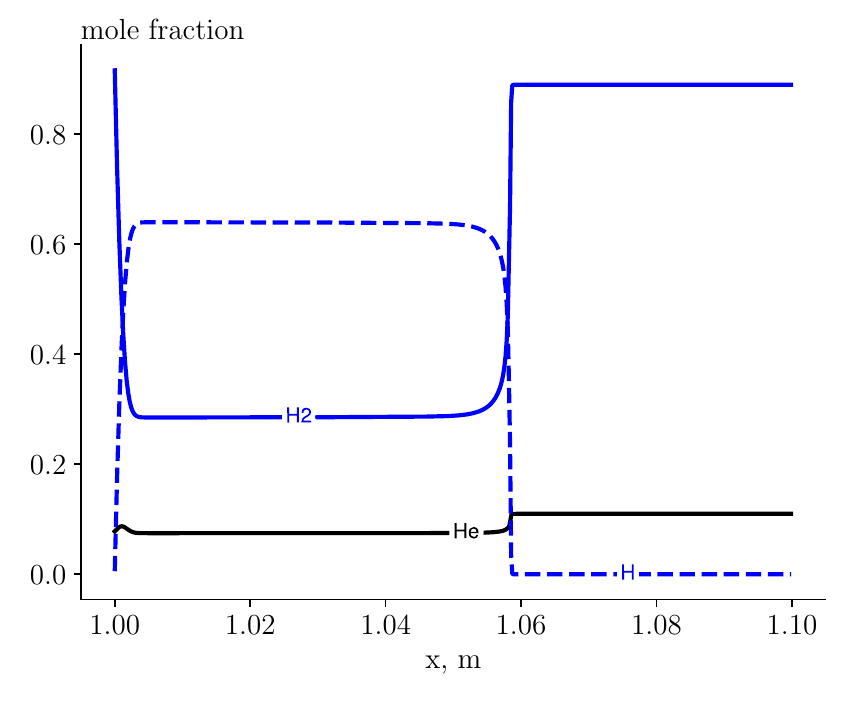}
        \caption{Mole fraction}
        \label{fig:composition_200_3000}
    \end{subfigure}
     \begin{subfigure}[b]{0.45\textwidth}
        \centering
        \includegraphics[width=\textwidth]{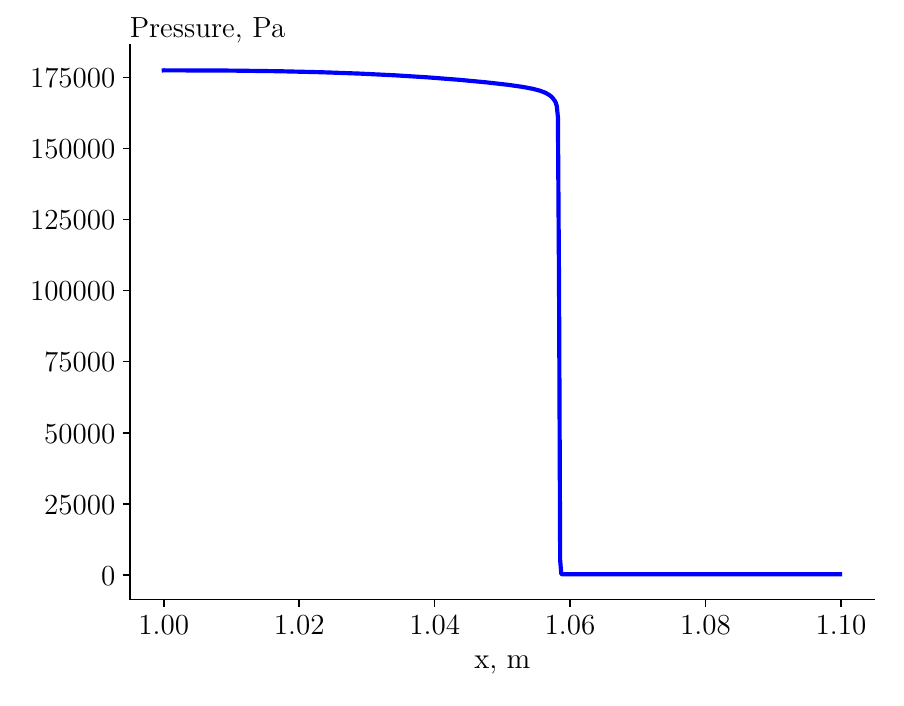}
        \caption{Pressure}
        \label{fig:pressure_200_3000}
    \end{subfigure}
    \\
    \begin{subfigure}[b]{0.45\textwidth}
        \centering
        \includegraphics[width=\textwidth]{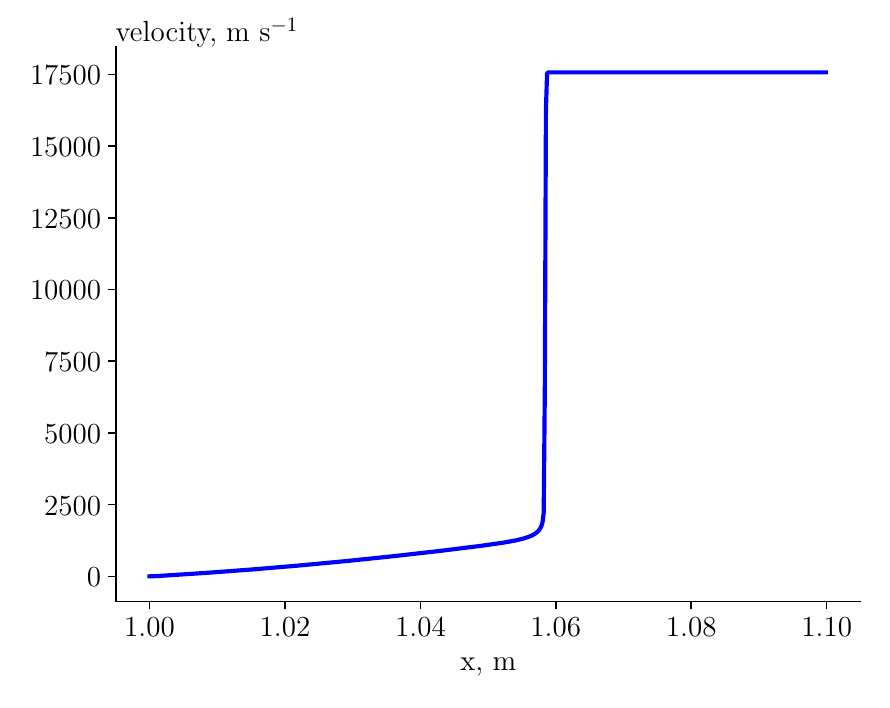}
        \caption{Velocity}
        \label{fig:velocity_200_3000}
    \end{subfigure}
     \begin{subfigure}[b]{0.45\textwidth}
        \centering
        \includegraphics[width=\textwidth]{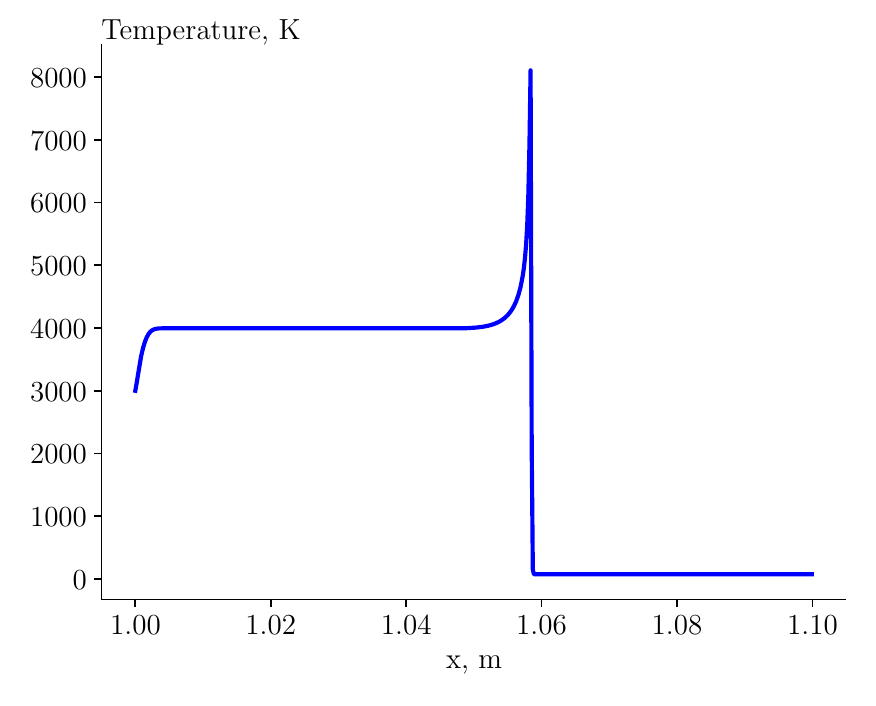}
        \caption{Temperature}
        \label{fig:temperature_200_3000}
    \end{subfigure}
    \caption{Stagnation-line flow at $200~\mathrm{km}$ altitude and a prescribed surface temperature of $3000~\mathrm K$}
    \label{fig:200KM_3000K}
  \end{figure}

\Cref{fig:200KM_3000K} shows a steady flow solution at $200~\si{\km}$ altitude and $T_{\wall}=3000~\si{\K}$, near peak heating.
The hydrogen mole-fraction profiles in \cref{fig:composition_200_3000} show dissociation immediately downstream of the shock, approximately $6~\si{\cm}$ upstream of the surface.
The temperature profile in \cref{fig:temperature_200_3000} exhibits a plateau near 4000~\si{\K} downstream of the shock.
Closer to the surface, the temperature decreases, the atomic-hydrogen mole fraction falls, and the molecular-hydrogen mole fraction rises.

\begin{figure}[ht]
    \centering
    \includegraphics[width=0.65\linewidth]{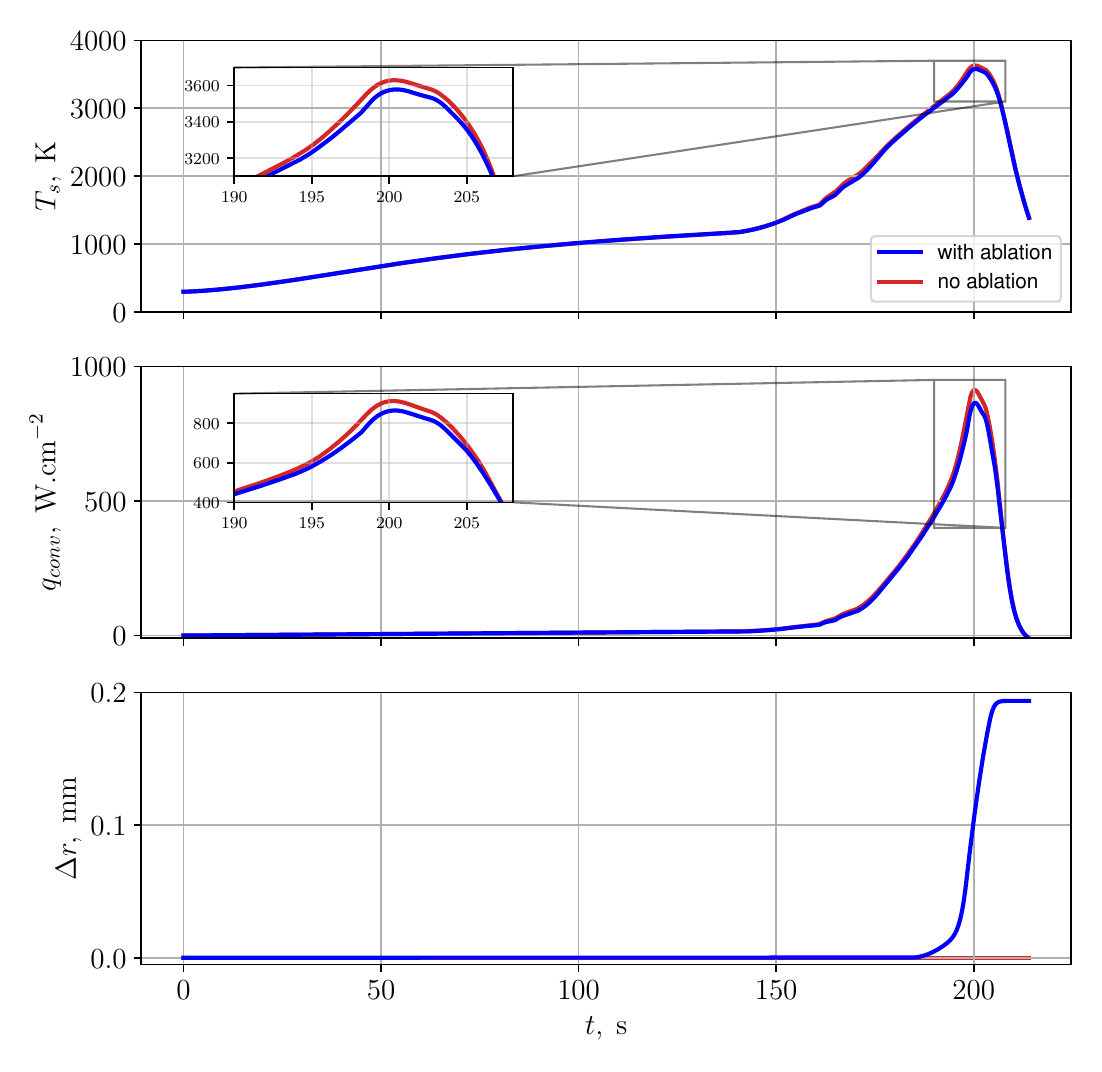}
    \caption{Coupled response along the test trajectory with or without carbon sublimation}
    \label{fig:base:sol_ablation}
\end{figure}

\Cref{fig:base:sol_ablation} shows the surface temperature $T_{\wall}$, convective heat flux $q_{\mathrm{conv}}$, and recession $\Delta r$ along the trajectory.
The final surface recession is approximately 0.2~\si{\milli\meter} for this simplified physical model.

To isolate the effect of sublimation, we compare these results with the nonablating calculation of our earlier study~\cite{dias2026high}. Both calculations use the fully catalytic boundary condition.
They produce nearly identical surface temperature evolutions, and the simulations behave very similarly overall, as shown in the figure.
The calculation with sublimation gives a surface temperature up to approximately 70~\si{\K} lower than the nonablating calculation at peak heating.
This is consistent with heat flux shielding by the outward gaseous flux at the surface. Minor differences for $t<150$ s result from minor discrepancies in the interpolated hypersonic heat flux data.

\subsection{Time-step adaptation and coupling stability}

We next compare the temperature and heat-flux histories, coupling time steps, and solver-evaluation counts for the selected schemes.

\begin{figure}[h]
    \centering
    \includegraphics[width=0.95\linewidth]{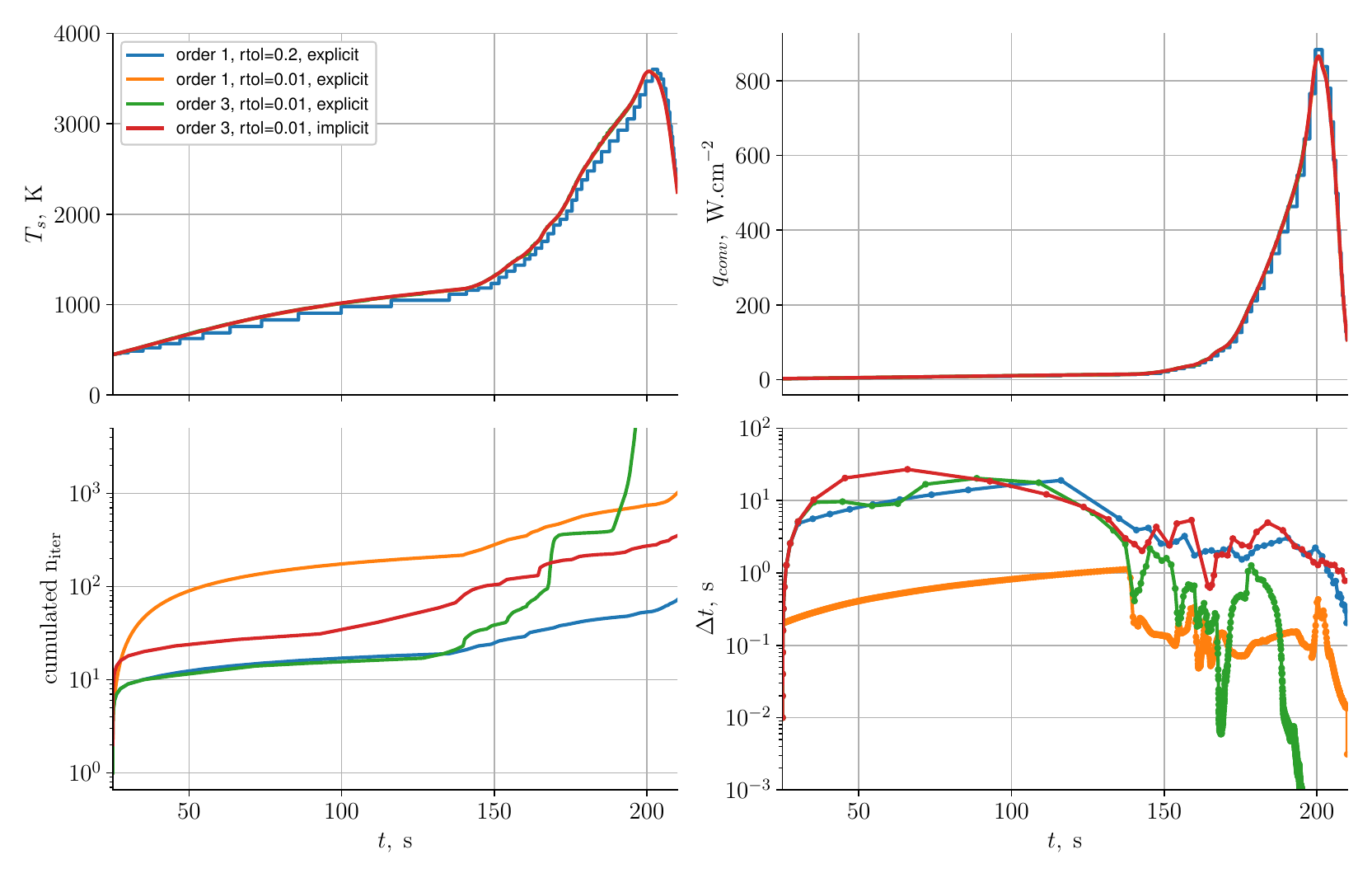}
    \caption{Comparison of adaptive multistep coupling schemes}
    \label{fig:results:exp_ordre_1_3_imp_vs_exp}
\end{figure}

\Cref{fig:results:exp_ordre_1_3_imp_vs_exp} shows the evolution of the surface temperature $T_{\wall}$ and heat flux $q_{\mathrm{conv}}$ for adaptive explicit couplings of order 1 and 3, as well as the 3\textsuperscript{rd}-order implicit variant, with various error tolerances $\mathrm{rtol}$.
The evolution of the coupling time step $\Delta t$ and the cumulated number of calls to the separate solvers are also reported.
The implicit coupling uses simple fixed-point iterations at each step to solve \cref{eq:fixedpoint}.
The simulations start at $t=25$~\si{\second} from a refined solution started at $t=0$~\si{\second} and a material at a uniform temperature of $300$~\si{\K}. This minimizes the strong initial $\sqrt{t}$ surface temperature evolution, which greatly deteriorates the performance of low-order schemes.

The solutions follow similar heating histories, although their temporal resolution differs.
Only the 1\textsuperscript{st}-order coupling with a loose tolerance $\mathrm{rtol}=0.2$ yields a rough staircase-like evolution, which is slightly offset from the true solution.

We use the number of solver evaluations, i.e., fixed-point operator evaluations, as a proxy for computational work, since in practice one coupling iteration requires one quasi-steady hypersonic solve whose computational cost dominates. This includes the effect of implicit iterations and step refusal. A direct flow--material calculation requires repeated steady flow solutions, whereas the present comparison replaces those solves with flow-table evaluations.

We see that the 1\textsuperscript{st}-order explicit coupling with the loose error tolerance
captures the time interval of interest for the peak heating with only a few iterations, albeit with a visible inaccuracy.
Its cost, however, becomes prohibitive for lower values of $\mathrm{rtol}$.
The comparison would be even worse if the initial transient from $t=0$ were simulated, as seen in earlier work \cite{dias2026high}.
The third-order explicit coupling (green) undergoes a substantial time-step reduction after $t=180$~\si{\second}.
This may be attributed to its decreased stability compared to the 1\textsuperscript{st}-order explicit coupling~\cite{coupled2023}.

In contrast, the implicit 3\textsuperscript{rd}-order coupling yields very good results with $\mathrm{rtol}=10^{-2}$, using comparable time step sizes to those of the 1\textsuperscript{st}-order explicit coupling with the much looser tolerance $\mathrm{rtol}=0.2$.
Its cost is higher because of the fixed-point procedure, but the accuracy difference is telling.
Although not shown here, it has been determined that a 3\textsuperscript{rd}-order implicit coupling with $\mathrm{rtol}=5\times 10^{-2}$ would match the iteration count of the looser 1\textsuperscript{st}-order explicit simulation while producing an already much more accurate result.

These results show the advantage of the higher-order coupling schemes, as well as the benefit of using a simple fixed-point procedure to obtain an implicit coupling.
The error estimate in \cref{section:coupling:error_estimate} also applies to first-order explicit coupling and provides a way to adapt its coupling time step.

Accelerated fixed-point schemes, e.g., Newton, quasi-Newton, or dynamic relaxation, did not provide a noticeable performance improvement, since the fixed-point converged quickly enough. They will, however, be necessary in coupled problems where the fixed-point only converges well for unreasonably low time steps.
Specific studies to further optimize this process by reusing information from past coupling-step iterations will be the subject of future work, since specific care should be taken due to the evolving nonlinearities and time step value, which both modify the underlying fixed-point operator.

\subsection{Work--precision comparison}

We compare the accuracy and computational work of explicit and implicit coupling across different orders.
For each coupling mode and order, we run 8 adaptive simulations with $\mathrm{rtol}$ values equally spaced on a log scale from $0.3$ to $10^{-5}$.
For each simulation, we record the number of solver evaluations as a proxy for computational work.
To quantify accuracy, we compute the maximum absolute error over time in the time-integrated conductive heat flux entering the solid, relative to an eighth-order implicitly coupled reference solution with $\mathrm{rtol}=10^{-7}$. The integral reaches approximately $1.9\times10^4~\mathrm{J\,cm^{-2}}$ at the end of the simulation, so a 1\% error means that, at least at one point in time, the energy error was approximately $2\times10^2~\mathrm{J\,cm^{-2}}$. Other time-integrated metrics behaved similarly.

\begin{figure}[h]
    \centering
    \includegraphics[width=0.7\linewidth]{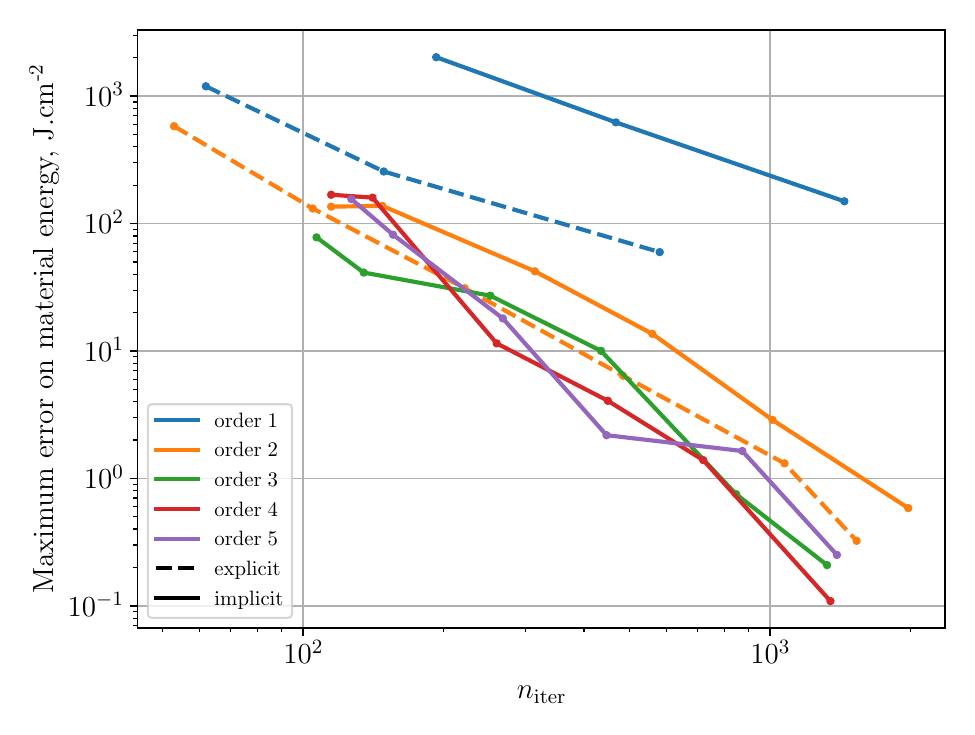}
    \caption{Work--precision comparison of coupling schemes for the Uranus entry test case}
    \label{fig:workprecision}
\end{figure}

\Cref{fig:workprecision} shows the obtained work-precision diagram, i.e., curves of achieved error as a function of the number of iterations performed.
It should be noted that explicit couplings are only shown for 1\textsuperscript{st}- and 2\textsuperscript{nd}-order couplings.
Indeed, higher-order explicit couplings suffer from instabilities which lead to large drops in time step, requiring more than $10^4$ iterations in total.

We see that the 1\textsuperscript{st}-order implicit coupling is the least efficient.
This is consistent with the fact that, for order 1, the implicit coupling does not improve the error constant associated with the coupling \cite{simon_multistep_2025}, and that it requires additional fixed-point iterations at each step.
At looser error targets, second-order explicit coupling requires fewer solver evaluations than its implicit counterpart in this test case.

However, starting at about 200 iterations, the implicit couplings of order 3 to 5 produce rather more accurate results than the explicit couplings, although the second-order explicit coupling remains close.
Interestingly enough, the corresponding convergence curves are very close to each other.
It has been observed that these couplings produce similar time steps and error accumulation across steps, but it has not yet been possible to definitively identify the origin of this phenomenon.
Although not shown here, it turns out that the error on the accumulated thermal energy in the solid decreases linearly with $\mathrm{rtol}$, which confirms that the error estimate behaves well.

For a desired level of accuracy, the work-precision diagram lets us pick the most suitable coupling scheme: the lowest curve at that precision level, i.e., the method that requires the fewest iterations.
The relative efficiency depends on the error target; second-order explicit coupling remains competitive in this test case.
These comparisons characterize the trade-off between coupling accuracy and solver-evaluation count for the simplified entry problem.

\section{Conclusion}

This study introduces an innovative high-order flow-material coupling analysis aimed at simulating the material behavior of a TPS during atmospheric entry.
By simplifying primarily the number of spatial dimensions considered, the model maintains a detailed physical representation of the involved phenomena while minimizing computational costs, facilitating extensive studies of coupling dynamics.

The multistep coupling strategy extends the typical 1\textsuperscript{st}-order partitioned coupling methods to higher orders, offering the added advantages of enabling error-based adaptive time-stepping as well as providing a generic framework for implicit coupling.
Its implementation in multiphysics entry simulations demonstrates several key improvements over traditional manual approaches.
Adaptive time-stepping enhances the accuracy and efficiency of solving coupled dynamics, eliminating the need for manual selection of intermediate time steps for solutions,
while ensuring a prescribed level of accuracy.
Additionally, high-order couplings significantly boost the accuracy of the coupled solution without increasing computational expense.
Finally, the implicit multistep coupling variant addresses stability issues that explicit coupling strategies face, particularly at higher orders.

For TPS design, precise and cost-effective two-way coupled simulations of flow-material interaction are crucial.
This methodology is shown to reduce the number of coupling steps by an order of magnitude compared to traditional explicit methods, even under stringent heating constraints, making it a promising strategy for future studies.

Ongoing work includes developing the \textsc{Catapult} temporal coupling library, which enables the multistep strategy through a simple cross-language API and supports its application to many multiphysics scenarios, including higher-dimensional computations for hypersonic entry heating.

\section*{Acknowledgments}
The support of ONERA is gratefully acknowledged.
Bruno Dias’ research was supported by an appointment to the NASA Postdoctoral Program at the NASA Ames Research Center, administered by Oak Ridge Associated Universities under contract with NASA.

\bibliography{references}

\begin{thebibliography}{43}
\newcommand{\enquote}[1]{``#1''}
\providecommand{\natexlab}[1]{#1}
\providecommand{\url}[1]{\texttt{#1}}
\providecommand{\urlprefix}{URL }
\expandafter\ifx\csname urlstyle\endcsname\relax
  \providecommand{\doi}[1]{\discretionary{}{}{}https://doi.org/#1}\else
  \providecommand{\doi}[1]{\discretionary{}{}{}\urlstyle{rm}\url{https://doi.org/#1}}\fi

\bibitem[{Dias et~al.(2023)Dias, Zibitsker, Meurisse, and Mansour}]{Dias2023}
Dias, B., Zibitsker, A.~L., Meurisse, J.~B., and Mansour, N.~N.,
  \enquote{Towards a flow-material unified solver for heatshield modeling,}
  \emph{AIAA SCITECH 2023 Forum}, American Institute of Aeronautics and
  Astronautics, 2023.
\newblock \doi{10.2514/6.2023-2718}, {A}IAA 2023-2718.

\bibitem[{Dias et~al.(2024)Dias, Panerai, Meurisse, and Mansour}]{Dias2024}
Dias, B., Panerai, F., Meurisse, J.~B., and Mansour, N.~N., \enquote{Numerical
  Simulation of FiberForm Using a Unified Flow-Material Approach: A Comparison
  With Flow-Tube Reactor Experiments,} \emph{AIAA AVIATION FORUM AND ASCEND
  2024}, American Institute of Aeronautics and Astronautics, 2024.
\newblock \doi{10.2514/6.2024-3907}.

\bibitem[{Schrooyen et~al.(2016)Schrooyen, Hillewaert, Magin, and
  Chatelain}]{Schrooyen2016a}
Schrooyen, P., Hillewaert, K., Magin, T.~E., and Chatelain, P., \enquote{{Fully
  implicit Discontinuous Galerkin solver to study surface and volume ablation
  competition in atmospheric entry flows},} \emph{International Journal of Heat
  and Mass Transfer}, Vol. 103, No. Supplement C, 2016, pp. 108 -- 124.
\newblock \doi{10.1016/j.ijheatmasstransfer.2016.07.022}.

\bibitem[{Weng and Martin(2017)}]{Weng2017}
Weng, H., and Martin, A., \enquote{{Development of a Universal Solver and Its
  Application to Ablation Problems},} \emph{47th {AIAA} Thermophysics
  Conference}, American Institute of Aeronautics and Astronautics, 2017.
\newblock \doi{10.2514/6.2017-3355}.

\bibitem[{Duzel and Martin(2020)}]{Duzel2020}
Duzel, U., and Martin, A., \enquote{{Modeling High Velocity Flow Through Porous
  Media},} \emph{{AIAA} Scitech 2020 Forum}, American Institute of Aeronautics
  and Astronautics, 2020.
\newblock \doi{10.2514/6.2020-0486}.

\bibitem[{Henneaux et~al.(2019)Henneaux, Schrooyen, Dias, Turchi, Chatelain,
  and Magin}]{Henneaux2019}
Henneaux, D., Schrooyen, P., Dias, B., Turchi, A., Chatelain, P., and Magin,
  T., \enquote{{Towards a High-Fidelity Multiphase Solver with Application to
  Space Debris Aerothermal Ablation Modeling},} \emph{{AIAA} Aviation 2019
  Forum}, American Institute of Aeronautics and Astronautics, 2019.
\newblock \doi{10.2514/6.2019-2876}.

\bibitem[{Henneaux et~al.(2020)Henneaux, Schrooyen, Dias, Turchi, Chatelain,
  and Magin}]{Henneaux2020}
Henneaux, D., Schrooyen, P., Dias, B., Turchi, A., Chatelain, P., and Magin,
  T., \enquote{{Extended Discontinuous Galerkin Method for Solving Gas-Liquid
  Compressible Flows with Phase Transition},} \emph{{AIAA} {AVIATION} 2020
  {FORUM}}, American Institute of Aeronautics and Astronautics, 2020.
\newblock \doi{10.2514/6.2020-2971}.

\bibitem[{Liu et~al.(2005)Liu, Luke, and Cinnella}]{liu2005coupling}
Liu, Q., Luke, E., and Cinnella, P., \enquote{Coupling heat transfer and fluid
  flow solvers for multidisciplinary simulations,} \emph{Journal of
  Thermophysics and Heat Transfer}, Vol.~19, No.~4, 2005, pp. 417--427.

\bibitem[{Zibitsker et~al.(2022{\natexlab{a}})Zibitsker, McQuaid, Brehm, and
  Martin}]{Zibitsker2022a}
Zibitsker, A.~L., McQuaid, J.~A., Brehm, C., and Martin, A.,
  \enquote{Fully-Coupled Simulation of Low Temperature Ablator and Hypersonic
  Flow Solver,} \emph{AIAA SciTech 2022 Forum}, 2022{\natexlab{a}}, p. 0676.
\newblock \doi{10.2514/6.2022-0676}.

\bibitem[{Zibitsker et~al.(2022{\natexlab{b}})Zibitsker, McQuaid, Brehm, and
  Martin}]{Zibitsker2022}
Zibitsker, A.~L., McQuaid, J.~A., Brehm, C., and Martin, A., \enquote{Study of
  a Two-Dimensional Shape Change of Blunt-Body Geometries at Hypersonic
  Conditions Using Fully Coupled Simulation,} \emph{AIAA Aviation 2022 Forum},
  2022{\natexlab{b}}, p. 4006.
\newblock \doi{10.2514/6.2022-4006}.

\bibitem[{Schroeder et~al.(2024)Schroeder, Brock, Schulz, Bellas-Chatzigeorgis,
  Shrestha, Palmer, Stern, and Candler}]{Schroeder_2024}
Schroeder, O., Brock, J., Schulz, J.~C., Bellas-Chatzigeorgis, G., Shrestha,
  P., Palmer, G., Stern, E., and Candler, G.~V., \enquote{Ares: A Coupling
  Methodology for Ablation Modeling,} \emph{AIAA SCITECH 2024 Forum}, American
  Institute of Aeronautics and Astronautics, 2024.
\newblock \doi{10.2514/6.2024-1477}.

\bibitem[{Crouse et~al.(2025)Crouse, Hoss, Quinn, Radovitzky, Mclaughlin, and
  Falkiewicz}]{crouse2025step}
Crouse, J., Hoss, S.~A., Quinn, C.~T., Radovitzky, R., Mclaughlin, M., and
  Falkiewicz, N.~J., \enquote{A Step Towards the Full-Integrated
  Aero-Thermo-Chemo-Mechanics Simulation of Hypersonic Systems,} \emph{AIAA
  SCITECH 2025 Forum}, 2025, p. 2631.

\bibitem[{Dias(2020)}]{Dias2020b}
Dias, B., \enquote{{Thermal ablation and radiation modeling of meteor
  phenomena},} Ph.D. thesis, von Karman Institute for Fluid Dynamics \&
  Universit\'{e} catholique de Louvain, 2020.

\bibitem[{Schrooyen et~al.(2018)Schrooyen, Turchi, Hillewaert, Chatelain, and
  Magin}]{Schrooyen2018}
Schrooyen, P., Turchi, A., Hillewaert, K., Chatelain, P., and Magin, T.~E.,
  \enquote{Two-way coupled simulations of stagnation-point ablation with
  transient material response,} \emph{International Journal of Thermal
  Sciences}, Vol. 134, 2018, pp. 639 -- 652.
\newblock \doi{10.1016/j.ijthermalsci.2018.08.014}.

\bibitem[{Chen and Gök{\c{c}}en(2014)}]{Chen2014}
Chen, Y.-K., and Gök{\c{c}}en, T., \enquote{Implicit Coupling Approach for
  Simulation of Charring Carbon Ablators,} \emph{Journal of Spacecraft and
  Rockets}, Vol.~51, No.~3, 2014, pp. 779--788.
\newblock \doi{10.2514/1.A32753}.

\bibitem[{François and Massot(2023)}]{coupled2023}
François, L., and Massot, M., \enquote{Multistep interface coupling for
  high-order adaptive black-box multiphysics simulations,} \emph{10th edition
  of the {International} {Conference} on {Computational} {Methods} for
  {Coupled} {Problems} in {Science} and {Engineering}}, CIMNE, 2023.
\newblock \urlprefix\url{https://www.scipedia.com/public/2023w}.

\bibitem[{Simon et~al.(2025)Simon, François, and
  Massot}]{simon_multistep_2025}
Simon, A.~E., François, L., and Massot, M., \enquote{High-order multistep
  coupling: convergence, stability and PDE application,} \emph{Comptes Rendus.
  M{\'e}canique}, Vol. 353, No.~G1, 2025, pp. 1159--1184.

\bibitem[{Munaf\`{o} and Magin(2014)}]{Munafo2014}
Munaf\`{o}, A., and Magin, T.~E., \enquote{Modeling of stagnation-line
  nonequilibrium flows by means of quantum based collisional models,}
  \emph{Physics of Fluids}, Vol.~26, No.~9, 2014, p. 097102.
\newblock \doi{10.1063/1.4894842}.

\bibitem[{Klomfass and M{\"u}ller(1997)}]{Klomfass1997}
Klomfass, A., and M{\"u}ller, S., \enquote{Calculation of stagnation streamline
  quantities in hypersonic blunt body flows,} \emph{Shock Waves}, Vol.~7,
  No.~1, 1997, pp. 13--23.
\newblock \doi{10.1007/s001930050057}.

\bibitem[{Kitamura and Shima(2013)}]{Kitamura2013}
Kitamura, K., and Shima, E., \enquote{Towards shock-stable and accurate
  hypersonic heating computations: A new pressure flux for AUSM-family
  schemes,} \emph{Journal of Computational Physics}, Vol. 245, 2013, pp. 62 --
  83.
\newblock \doi{10.1016/j.jcp.2013.02.046}.

\bibitem[{Scoggins et~al.(2020)Scoggins, Leroy, Bellas-Chatzigeorgis, Dias, and
  Magin}]{Scoggins2020}
Scoggins, J.~B., Leroy, V., Bellas-Chatzigeorgis, G., Dias, B., and Magin,
  T.~E., \enquote{{Mutation++: MUlticomponent Thermodynamic And Transport
  properties for IONized gases in C++},} \emph{SoftwareX}, Vol.~12, 2020, p.
  100575.
\newblock \doi{10.1016/j.softx.2020.100575}.

\bibitem[{Magin(2004)}]{Magin2004}
Magin, T.~E., \enquote{{A Model for Inductive Plasma Wind Tunnels},} Ph.D.
  thesis, von Karman Institute for Fluid Dynamics \& Universit\'{e} Libre de
  Bruxelles, 2004.

\bibitem[{Magin and Degrez(2004{\natexlab{a}})}]{Magin2004a}
Magin, T.~E., and Degrez, G., \enquote{{Transport algorithms for partially
  ionized and unmagnetized plasmas},} \emph{Journal of Computational Physics},
  Vol. 198, 2004{\natexlab{a}}, pp. 424--449.
\newblock \doi{10.1016/j.jcp.2004.01.012}.

\bibitem[{Magin and Degrez(2004{\natexlab{b}})}]{Magin2004b}
Magin, T.~E., and Degrez, G., \enquote{Transport properties of partially
  ionized and unmagnetized plasmas,} \emph{Physical Review E}, Vol.~70, No.~4,
  2004{\natexlab{b}}.
\newblock \doi{10.1103/physreve.70.046412}.

\bibitem[{Dias et~al.(2020)Dias, Scoggins, and Magin}]{dias_luminosity_2020}
Dias, B., Scoggins, J.~B., and Magin, T.~E., \enquote{Luminosity calculation of
  meteor entry based on detailed flow simulations in the continuum regime,}
  \emph{Astronomy \& Astrophysics}, Vol. 635, 2020, p. A184.
\newblock \doi{10.1051/0004-6361/202037498}.

\bibitem[{Soucasse et~al.(2016)Soucasse, Scoggins, Rivi\`ere, Magin, and
  Soufiani}]{soucasse_flow-radiation_2016}
Soucasse, L., Scoggins, J.~B., Rivi\`ere, P., Magin, T.~E., and Soufiani, A.,
  \enquote{Flow-radiation coupling for atmospheric entries using a {Hybrid
  Statistical Narrow Band} model,} \emph{Journal of Quantitative Spectroscopy
  and Radiative Transfer}, Vol. 180, 2016, pp. 55--69.
\newblock \doi{10.1016/j.jqsrt.2016.04.008}.

\bibitem[{Scoggins et~al.(2015{\natexlab{a}})Scoggins, Soucasse, Rivi\`ere,
  Soufiani, and Magin}]{scoggins_adaptive_2015}
Scoggins, J.~B., Soucasse, L., Rivi\`ere, P., Soufiani, A., and Magin, T.~E.,
  \enquote{An adaptive hybrid statistical narrow band model for coupled
  radiative transfer in atmospheric entry flows,} \emph{Proceedings of the 8th
  European Symposium on Aerothermodynamics for Space Vehicles}, ESA/ESTEC,
  Lisbon, Portugal, 2015{\natexlab{a}}.

\bibitem[{Scoggins et~al.(2015{\natexlab{b}})Scoggins, Soucasse, Rivi\`ere,
  Soufiani, and Magin}]{scoggins_coupled_2015}
Scoggins, J.~B., Soucasse, L., Rivi\`ere, P., Soufiani, A., and Magin, T.~E.,
  \enquote{Coupled Flow, Radiation, and Ablation Simulations of Atmospheric
  Entry Vehicles using the {Hybrid Statistical Narrow Band Model},} \emph{45th
  AIAA Thermophysics Conference}, American Institute of Aeronautics and
  Astronautics, Dallas, Texas, 2015{\natexlab{b}}.
\newblock \doi{10.2514/6.2015-3112}.

\bibitem[{Helber et~al.(2016)Helber, Turchi, Scoggins, Hubin, and
  Magin}]{helber_experimental_2016}
Helber, B., Turchi, A., Scoggins, J.~B., Hubin, A., and Magin, T.~E.,
  \enquote{Experimental investigation of ablation and pyrolysis processes of
  carbon-phenolic ablators in atmospheric entry plasmas,} \emph{International
  Journal of Heat and Mass Transfer}, Vol. 100, 2016, pp. 810--824.
\newblock \doi{10.1016/j.ijheatmasstransfer.2016.04.072}.

\bibitem[{Turchi et~al.(2021)Turchi, Matesanz~Saiz, Magin, and
  Chazot}]{turchi_duplication_2021}
Turchi, A., Matesanz~Saiz, J.~J., Magin, T.~E., and Chazot, O.,
  \enquote{Duplication of hypersonic stagnation-region aerothermochemistry and
  gas-surface interaction in high-enthalpy ground testing,} \emph{Experiments
  in Fluids}, Vol.~62, No.~11, 2021, p. 238.
\newblock \doi{10.1007/s00348-021-03320-6}.

\bibitem[{Hairer and Wanner(1996)}]{hairer_book2}
Hairer, E., and Wanner, G., \emph{Solving ordinary differential equations II},
  Springer Berlin, 1996.

\bibitem[{Farhat and Lesoinne(2000)}]{farhat2000}
Farhat, C., and Lesoinne, M., \enquote{Two efficient staggered algorithms for
  the serial and parallel solution of three-dimensional nonlinear transient
  aeroelastic problems,} \emph{Computer Methods in Applied Mechanics and
  Engineering}, Vol. 182, No.~3, 2000, pp. 499--515.

\bibitem[{Strang(1968)}]{strang1968}
Strang, G., \enquote{On the construction and comparison of difference schemes,}
  \emph{SIAM journal on numerical analysis}, Vol.~5, No.~3, 1968, pp. 506--517.

\bibitem[{François(2022)}]{francois2022}
François, L., \enquote{Multiphysics modelling and simulation of solid rocket
  motor ignition,} Ph.D. thesis, Institut Polytechnique de Paris, 2022.
\newblock \urlprefix\url{https://theses.hal.science/tel-03670668}.

\bibitem[{Simon et~al.(2026)Simon, François, Asad, Quémerais, and
  Massot}]{nasa_summer_report_2026}
Simon, A., François, L., Asad, A., Quémerais, E., and Massot, M.,
  \enquote{Development of a high-order time-adaptive multistep coupling scheme
  in an HPC library for multiphysics applications,} Technical Memorandum -
  "Advances in Entry Systems Modeling: Modeling Summer Visit 2025 Technical
  Reports" NASA/TM-20260002490, NASA, Ames Research Center, Moffett Field,
  California, USA, March 2026.

\bibitem[{{National Academies of Sciences, Engineering, and
  Medicine}(2023)}]{Origins2022}
{National Academies of Sciences, Engineering, and Medicine}, \emph{Origins,
  Worlds, and Life: Planetary Science and Astrobiology in the Next Decade}, The
  National Academies Press, 2023.

\bibitem[{Simon et~al.(2021)Simon, Nimmo, and Anderson}]{Origins2021}
Simon, A., Nimmo, F., and Anderson, R., \enquote{Uranus Orbiter and Probe:
  Journey to an Ice Giants System,} Tech. rep., National Aeronautics and Space
  Administration, 2021.

\bibitem[{Carroll and Brandis(2023)}]{Carroll2023}
Carroll, A.~T., and Brandis, A.~M., \enquote{Stagnation Point Convective
  Heating Correlations for Entry into H2/He Atmospheres,} \emph{AIAA SCITECH
  2023 Forum}, American Institute of Aeronautics and Astronautics, 2023.
\newblock \doi{10.2514/6.2023-0208}.

\bibitem[{Leibowitz and Kuo(1976)}]{Leibowitz_1976}
Leibowitz, L.~P., and Kuo, T.-J., \enquote{Ionizational Nonequilibrium Heating
  During Outer Planetary Entries,} \emph{AIAA Journal}, Vol.~14, No.~9, 1976,
  pp. 1324--1329.
\newblock \doi{10.2514/3.61465}.

\bibitem[{Pirani et~al.(2004)Pirani, Alberti, Castro, Moix~Teixidor, and
  Cappelletti}]{Pirani_2004}
Pirani, F., Alberti, M., Castro, A., Moix~Teixidor, M., and Cappelletti, D.,
  \enquote{Atom–bond pairwise additive representation for intermolecular
  potential energy surfaces,} \emph{Chemical Physics Letters}, Vol. 394, No.
  1–3, 2004, pp. 37--44.
\newblock \doi{10.1016/j.cplett.2004.06.100}.

\bibitem[{Bellas-Chatzigeorgis et~al.(2022)Bellas-Chatzigeorgis, Haskins, and
  Scoggins}]{Bellas_Chatzigeorgis_2022}
Bellas-Chatzigeorgis, G., Haskins, J.~B., and Scoggins, J.~B.,
  \enquote{Transport properties for neutral C, H, N, O, and Si-containing
  species and mixtures from the Gordon and McBride thermodynamic database,}
  \emph{Physics of Fluids}, Vol.~34, No.~8, 2022.
\newblock \doi{10.1063/5.0098060}.

\bibitem[{Park et~al.(2001)Park, Jaffe, and Partridge}]{Park2001}
Park, C., Jaffe, R., and Partridge, H., \enquote{Chemical-{Kinetic}
  {Parameters} of {Hyperbolic} {Earth} {Entry},} \emph{Journal of Thermophysics
  and Heat Transfer}, Vol.~15, No.~1, 2001, pp. 76--90.
\newblock \doi{10.2514/2.6517}.

\bibitem[{Dias et~al.(2026)Dias, Fran{\c{c}}ois, Massot, and
  Simon}]{dias2026high}
Dias, B., Fran{\c{c}}ois, L., Massot, M., and Simon, A.~E., \enquote{High-Order
  Adaptive Flow-Material Coupled Simulation of Uranus Orbiter and Probe Entry,}
  \emph{AIAA SCITECH 2026 Forum}, 2026, p. 2937.

\end{thebibliography}

\end{document}